\documentclass[11pt,a4paper]{amsart}
\usepackage[all]{xy}
\usepackage{amssymb}
\usepackage{amsmath}
\usepackage{bm}
\usepackage[colorlinks,linkcolor=blue]{hyperref}
\usepackage{color,xcolor,dsfont}
\usepackage{enumerate}
\usepackage{epsfig}
\usepackage{extarrows}
\usepackage{framed}
\usepackage{graphicx}
\usepackage{marvosym}
\usepackage{mathrsfs}
\usepackage{setspace} 
\usepackage{tikz}
\usepackage{tikz-cd}

\newcommand{\scha}{\mathcal{A}}
\newcommand{\schb}{\mathcal{B}}
\newcommand{\schc}{\mathcal{C}}

\newcommand{\schk}{\mathcal{K}}
\newcommand{\scht}{\mathcal{T}}
\newcommand{\schx}{\mathcal{X}}

\newcommand{\shb}{\mathscr{B}}

\newcommand{\sho}{\mathscr{O}}

\newcommand{\shv}{\mathscr{V}}

\DeclareMathOperator{\deriver}{R}

\DeclareMathOperator{\Pic}{Pic}

\DeclareMathOperator{\Hom}{Hom}

\DeclareMathOperator{\Rdim}{Rdim}

\newcommand{\bz}{\mathbb{Z}}

\newcommand{\bc}{\mathbb{C}}

\newcommand{\bp}{\mathbb{P}}

\newcommand{\defi}[1]{{\textbf{\emph{#1}}}}
\newcommand{\cate}[1]{{\textbf{\textup{#1}}}}
\newcommand{\funct}[1]{{\textup{\textbf{\textsf{#1}}}}}

\theoremstyle{plain}
\newtheorem{theorem}{Theorem}[section]
\newtheorem{corollary}[theorem]{Corollary}
\newtheorem{lemma}[theorem]{Lemma}
\newtheorem{proposition}[theorem]{Proposition}

\newtheorem{conjecture}[theorem]{Conjecture}

\theoremstyle{definition}
\newtheorem{definition}[theorem]{Definition}

\newtheorem{example}[theorem]{Example}

\author{Ziqi Liu}
\title[Rouquier dimension estimate]{An estimate of the Rouquier dimension of Kuznetsov components of cubic threefolds}
\address{Dipartimento di Matematica “F. Enriques”, Universit`a degli Studi di Milano, Via Cesare Saldini 50, 20133 Milano, Italy.}
\email{ziqi.liu@unimi.it}



\thanks{The author is a member of the INdAM group GNSAGA (2025-2026) and is partly supported by FIS 3 Starting Grant No. FIS-2024-04715}

\begin{document}

\begin{abstract}
This note shows that the Rouquier dimension of Kuznetsov components of smooth cubic threefolds is one or two using the Clifford algebra description of these Kuznetsov components.
\end{abstract}

\maketitle

\section{Introduction}

The notion of the Rouquier dimension of a triangulated category was formulated in \cite{Rou08} based on \cite{BVB03}. It has interesting applications in algebraic geometry (e.g.~\cite{Ol23}) and representation theory (e.g.~\cite{Rou06}).

One of the most prominent questions about the Rouquier dimension is the following conjecture of Orlov. A weak version of this conjecture has been verified by Olander \cite{Ol23} and recent preprints \cite{Car26,HS26} claim two proofs of this conjecture with the help of AI. Moreover, there are some other partial results on this conjecture, see e.g.~\cite{BC23,BF12,BFK14,FH23,HHL24,Pir23} and \cite{KP26}.

\begin{conjecture}[Orlov \cite{Or09}]\label{1_conjecture}
One has 
$$\Rdim\cate{D}^b(X)=\dim X$$ 
for any smooth quasi-projective variety $X$.
\end{conjecture}

One direction of this conjecture has been verified by Rouquier.

\begin{proposition}[{{\cite[Proposition 7.16]{Rou08}}}]\label{1_conjecture-rem}
One has $\Rdim\cate{D}^b(X)\geq\dim X$ for a reduced separated scheme $X$ of finite type.
\end{proposition}

Besides the bounded derived categories of quasi-projective varieties, there is another important family of triangulated categories called the Kuznetsov components. The Kuznetsov component of a Fano variety $X$ is an admissible subcategory $\schk_X$ of $\cate{D}^b(X)$ which encodes rich information about $X$.

The Kuznetsov component of a Fano variety does not have a general universal definition and there are commonly accepted formulations for Fano hypersurfaces \cite{Ku04} and Picard rank one del Pezzo threefolds \cite{Ku09}. The reader can find the explicit definitions in Section \ref{00_S3}.

A general analogue of Conjecture \ref{1_conjecture} for these Kuznetsov components is unclear. Table \ref{00_table1} lists some known results about Fano hypersurfaces.

\begin{table}[htbp] \centering \caption{On some smooth Fano hypersurfaces} 
\label{00_table1}	
\begin{tabular}{|c|c|c|} \hline  
$X$ & $\Rdim\schk_X$ & Remark \\ \hline 
quadric hypersurfaces & 0 & \cite{Ka88}, see Corollary \ref{3_quadric}\\ \hline  
cubic surfaces & 1 & \cite{Pir23}, see Proposition \ref{3_cubic-2fold} \\
cubic threefolds & ? & expected to be 1 cf. \cite{EL21}  \\
cubic fourfolds & 2? & expected, see \cite{Ku10} and \cite{Car26,HS26} \\
 \hline 

\end{tabular} \end{table}

Based on this table, it is natural to expect that $1\leq \Rdim\schk_Y\leq 2$ for any cubic threefold $Y$ by the estimate of the nearby Fano hypersurfaces. This expectation can also be seen from the perspective of del Pezzo threefolds, because cubic threefolds are degree three del Pezzo threefolds with Picard rank one (see Table \ref{00_table2}). 

\begin{table}[htbp] \centering \caption{On del Pezzo threefolds with $\rho=1$} \label{00_table2}
\begin{tabular}{|c|c|c|} \hline  
		degree $d$ & $\Rdim\schk_{Y_d}$ & Remark \\ \hline 
		$5$ & 1 & \cite{EL21,Ku09}, see Proposition \ref{3_del-Pezzo}  \\
		$4$ & 1 & \cite{Ku09,Or09}, see Proposition \ref{3_del-Pezzo} \\
		$3$ & ? & expected to be 1 cf. \cite{EL21} \\
		$2$ & 2? & \cite{Car26,HS26,Rou08,Sun19}, see Proposition \ref{3_del-Pezzo} \\
		$1$ & $\geq 2$ & \cite{DJR25,Rou08,Sun19}, see Proposition \ref{3_del-Pezzo} \\
		\hline 
		
\end{tabular} \end{table}

In this note, we provide the expected bound for the Rouquier dimension of Kuznetsov components of cubic threefolds.

\begin{theorem}[Corollary \ref{4_cubic-3fold}]\label{1_main}
Consider a cubic threefold $Y$, then 
$$1\leq \Rdim\schk_Y\leq 2.$$
\end{theorem}

The main idea is to use the Clifford algebra description of $\schk_Y$ in \cite{BMMS12} to embed the Kuznetsov component $\schk_Y$ into $\cate{D}^b(\bp^2,\shb_0)$ for some sheaf $\shb_0$ and compute the Rouquier dimension of $\cate{D}^b(\bp^2,\shb_0)$. 

\subsection{Organization}
Section \ref{00_S2} introduces the definitions and some necessary facts about the Rouquier dimension. Section \ref{00_S3} recalls Kuznetsov components of some Fano varieties. Section \ref{00_S4} shows Theorem \ref{1_main} in this note.

\subsection{Conventions}
This article works over the field of complex numbers and triangulated categories are assumed to be essentially small. The functors between triangulated categories are exact. Hypersurfaces and del Pezzo threefolds are always smooth.

\section{Rouquier dimension}\label{00_S2}
Let $\scht$ be a triangulated category and let $\Delta_{\scht}$ be the set of exact triangles in it. As in \cite[Section 1.3.9]{BBD82}, we define $\scha\star\schb$ to be the collection
$$\{X\in\scht\mid\exists A\rightarrow X\rightarrow B\rightarrow A[1]\textup{ in }\Delta_{\scht}\textup{ for some }A\in\scha,B\in\schb\}$$
for any two collections $\scha,\schb\subset\scht$ of objects in $\scht$.

Also, for any collection $\schc\subset\scht$, we define $\langle\schc\rangle_1$ to be the smallest strictly full subcategory which contains $\schc$ and is preserved by taking shifts, direct summands, and finite direct sums. 

Inductively, we can define $\langle\schc\rangle_{n+1}:=\langle\langle\schc\rangle_n\star\langle\schc\rangle_1\rangle_1$ for every $n$. It is clear that $\langle\langle\schc\rangle_{n}\rangle_1=\langle\schc\rangle_n$ and $\langle\schc\rangle_{n+1}\supseteq\langle\schc\rangle_n$. 

The following definition was first introduced in \cite{BVB03}.

\begin{definition}
Let $\scht$ be a triangulated category. Then a \defi{strong generator} $E$ of $\scht$ is an object such that $\scht=\langle E\rangle_n$ for some $n$.
\end{definition}

Then one can define the Rouquier dimension.

\begin{definition}
Let $\scht$ be a triangulated category. Then
$$\Rdim\scht:=\min\{n\mid\exists E\in\scht\textup{ s.t. }\langle E\rangle_{n+1}=\scht\}\in\bz_{\geq0}\cup\{\infty\}$$
is called the \defi{Rouquier dimension} of $\scht$.
\end{definition}

An object $E$ in $\scht$ is called \emph{exceptional} if one has $\deriver\Hom(E,E)=\bc[0]$. 

\begin{example}\label{2_Rdim-exceptional}
Let $E\in\scht$ be an exceptional object, and $\langle E\rangle\subset\scht$ be the smallest triangulated subcategory generated by $E$. Then it is straightforward to check $\langle E\rangle=\langle E\rangle_1$. So one has $\Rdim\langle E\rangle=0$.
\end{example}

The Rouquier dimension of a triangulated category is compatible with semiorthogonal decompositions as follows.

\begin{lemma}[{{\cite[Lemma 3.5]{Rou08}}}]\label{2_Rdim-low-bound}
Consider a semiorthogonal decomposition $\scht=\langle\scht_1,\dots,\scht_n\rangle$ for some $n\geq1$, then one has $\Rdim{\scht}\leq n-1+\Rdim{\scht_1}+\cdots+\Rdim{\scht_n}$.
\end{lemma}

A subcategory $\schc\subset\scht$ is called \emph{dense} if each object in $\scht$ is isomorphic to a direct summand of an object in $\schc$.

\begin{lemma}[{{\cite[Lemma 3.4]{Rou08}}}]\label{2_Rdim-dense}
Consider a functor $\funct{A}\colon\scht\rightarrow\scht'$ between two triangulated categories with dense essential image, then $\Rdim\scht'\leq\Rdim\scht$.
\end{lemma}

Also, it is shown in \cite[Proposition 3.32]{Sun19} that the equivariant category associated with a finite group action preserves the Rouquier dimension. The reader is referred to \cite{Ela15,Sun19} for relevant definitions.

\begin{proposition}[Sun]\label{2_Rdim-equivariant}
Consider a triangulated category $\scht$ and an action of a finite group $G$ on $\scht$ such that the equivariant category $\scht_G$ admits a canonical triangulated structure, then one has $\Rdim\scht=\Rdim\scht_G$.
\end{proposition}

\section{Kuznetsov components}\label{00_S3}

This section introduces the definition of Kuznetsov components for hypersurfaces and del Pezzo threefolds and points out the known results about their Rouquier dimensions from the literature.

\subsection{Kuznetsov components of hypersurfaces}
The Kuznetsov components of Fano hypersurfaces were first introduced in \cite{Ku04} and have since been extensively studied, see e.g.~\cite{HR19,Ku19,LZ25,Pir24}.

\begin{definition}
Let $X\subset\bp^{n+1}$ be a smooth Fano hypersurface of degree $d$ (so that $d\leq n+1$). Then the subcategory
$$\schk_X:=\{E\in\cate{D}^b(X)\mid \deriver\Hom(\sho_X(i),E)=0\textup{ for }i=0,\dots,n+1-d\}$$
is called the \defi{Kuznetsov component} of $X$.
\end{definition}

It is known that the Kuznetsov components of quadric hypersurfaces have simple structures.

\begin{theorem}[Kapranov \cite{Ka88}]\label{3_quadric-Ka}
Consider the Kuznetsov component $\schk_X$ of a quadric hypersurface $X\subset\bp^{n+1}$, then
\begin{enumerate}
	\item $\schk_X\cong\langle S_0\rangle$ for an exceptional object $S_0$ if $n$ is odd;
	\item $\schk_X\cong\langle S_1\rangle\oplus\langle S_2\rangle$ for exceptional objects $S_1,S_2$ if $n$ is even.
\end{enumerate}

\end{theorem}

Consequently, one can directly see the Rouquier dimension of the Kuznetsov components using Example \ref{2_Rdim-exceptional} and Lemma \ref{2_Rdim-dense}.

\begin{corollary}\label{3_quadric}
The Rouquier dimension of the Kuznetsov component of any quadric hypersurface $X\subset\bp^{n+1}$ is zero.
\end{corollary}

Moreover, the Rouquier dimension of the Kuznetsov component $\schk_S$ of a cubic surface $S$ has been essentially computed in \cite{Pir23} using Elagin's results on quivers \cite[Theorem 1.2]{Ela22}.

\begin{proposition}\label{3_cubic-2fold}
Consider a cubic surface $S$, then $\Rdim\schk_S= 1$.
	
\begin{proof}
A cubic surface $S$ is the blow up of $\bp^2$ at six points in general position and it is known that $\cate{D}^b(\bp^2)=\langle\sho_{\bp^2},\sho_{\bp^2}(1),\sho_{\bp^2}(2)\rangle$ by Beilinson.
		
So one can apply \cite[Proposition 3.1]{Pir23} twice to obtain that
$$\cate{D}^b(S)=\langle\scha,\sho_S,\schb\rangle$$
where $\Rdim\scha=\Rdim\schb=0$. Thus, one has $\cate{D}^b(S)=\langle\scha,\schb',\sho_S\rangle$ and then $\schk_S=\langle\scha,\schb'\rangle$ where $\schb'$ is the left mutation of $\schb$ through $\sho_S$. So one can get the upper bound $\Rdim\schk_S\leq1$ by Lemma \ref{2_Rdim-low-bound}. 

On the other hand, one has $2\leq\Rdim\cate{D}^b(S)\leq 1 + \Rdim\schk_S$ by Lemma \ref{2_Rdim-low-bound}, Example \ref{2_Rdim-exceptional} and Proposition \ref{1_conjecture-rem}. Hence $\Rdim\schk_S=1$.
\end{proof}
\end{proposition}

\subsection{Kuznetsov components of del Pezzo threefolds}
A \emph{del Pezzo threefold} $Y$ is a smooth Fano threefold whose anti-canonical class $-K_Y$ has index two. In this note, we will only consider Kuznetsov components of del Pezzo threefolds of Picard rank one.

\begin{theorem}[{{\cite[Theorem 2.3]{Ku09}}} and \cite{Isk77}]\label{3_del-Pezzo-defi}
Consider a del Pezzo threefold $Y$ of Picard rank one and write $\Pic(Y)=\bz H$ with $-K_Y=2H$, then the degree $d=H^3$ satisfies $1\leq d\leq 5$. For each degree there is exactly one deformation family, with the following geometric description.
\begin{center}
	\renewcommand{\arraystretch}{1.15}
	\begin{tabular}{@{}c@{\qquad}p{0.79\linewidth}@{}}
		\hline
		$d$ & \textup{Geometric model} \\
		\hline
		$1$ & A sextic in $\bp(1,1,1,2,3)$ (a Veronese double cone). \\
		$2$ & A double cover of $\bp^3$ branched over a smooth quartic surface. \\
		$3$ & A cubic hypersurface in $\bp^4$. \\
		$4$ & A complete intersection of two quadrics in $\bp^5$. \\
		$5$ & A linear section $\operatorname{Gr}(2,5)\cap\bp^6$ of the Grassmannian in its Pl\"ucker embedding in $\bp^9$. \\
		\hline
	\end{tabular}
\end{center}
In this case, such a degree $d$ del Pezzo threefold is usually denoted by $Y_d$. 
\end{theorem}

The Kuznetsov components of these del Pezzo threefolds were introduced in \cite{Ku09} and shown to carry rich geometric information, see \cite{FLZ24,LRZ26}.

\begin{definition}
The subcategory
$$\schk_{Y_d}:=\{E\in\cate{D}^b(Y_d)\mid \deriver\Hom(\sho_{Y_d}(H),E)=\deriver\Hom(\sho_{Y_d},E)=0\}$$
is called the \defi{Kuznetsov component} of the del Pezzo threefold $Y_d$.
\end{definition}

The following statements come almost directly from the literature. Here one needs to assume the Orlov conjecture for Proposition \ref{3_del-Pezzo}\eqref{3_del-Pezzo(2)}.

\begin{proposition}\label{3_del-Pezzo}
Consider a del Pezzo threefold $Y_d$ as in Theorem \ref{3_del-Pezzo-defi}.
\begin{enumerate}
	\item $\Rdim\schk_{Y_5}=1$.
	\item $\Rdim\schk_{Y_4}=1$.
	\item\label{3_del-Pezzo(2)} $\Rdim\schk_{Y_2}\geq2$ and is $2$ if Conjecture \ref{1_conjecture} holds.
	\item $\Rdim\schk_{Y_1}\geq2$.
\end{enumerate}

\begin{proof}
(1) It is shown in \cite[Theorem 4.2]{Ku09} that $\schk_{Y_5}$ is equivalent to the bounded derived category of the Kronecker quiver $Q_3$ with three arrows. So one concludes by \cite[Example 7.1]{EL21}. 

(2) It is shown in \cite[Theorem 4.4]{Ku09} that $\schk_{Y_4}\cong\cate{D}^b(C)$ for a smooth projective curve $C$ of genus 2. So one concludes by \cite[Theorem 6]{Or09}.

(3) One has $\schk_{Y_2}\cong\cate{D}^b(S)_{\mathfrak{S}_2}$ for an action of a cyclic group of order two on $\cate{D}^b(S)$ for a smooth projective surface $S$ by \cite[Section 8.1]{KP17}. So one concludes by Proposition \ref{2_Rdim-equivariant} and Proposition \ref{1_conjecture-rem} or Orlov conjecture.

(4) It is shown in \cite[Example 3.7(1)]{DJR25} there exists an action of a cyclic group of order two on $\schk_{Y_1}$ such that $(\schk_{Y_1})_{\mathfrak{S}_2}=\langle\cate{D}^b(S),E\rangle$ for an exceptional object $E$ and a smooth projective surface $S$. Then the assertion follows by combining Lemma \ref{2_Rdim-dense}, Proposition \ref{2_Rdim-equivariant}, and Proposition \ref{1_conjecture-rem}.
\end{proof}
\end{proposition}

\subsection{More on cubic threefolds}
Let $Y$ be a cubic threefold. In this note, we use another description of $\schk_Y$ developed in \cite[Section 2.1]{BMMS12} to get the desired bounds for $\Rdim\schk_Y$.

Choose a line $L\subset Y$, and let $\sigma\colon\tilde{Y}\rightarrow Y$ be the blow-up. Then projection from $L$ induces a conic fibration $\pi\colon\tilde{Y}\rightarrow\bp^2$, see \cite[Proposition 1.5.3]{HuCu}. 

Let $\shb_0$ (resp. $\shb_1$) be the sheaf of even (resp. odd) parts of the Clifford algebra corresponding to $\pi$, as in \cite[Section 3]{Ku08}. Then one has a bounded derived category $\cate{D}^b(\bp^2,\shb_0)$ of right $\shb_0$-modules on $\bp^2$.

\begin{theorem}[{{\cite[Section 2.1 and Proposition 2.9(i)]{BMMS12}}}]\label{3_cubic-3fold-BMMS}
The object $\shb_1$ is exceptional in $\cate{D}^b(\bp^2,\shb_0)$ and there exists an equivalence 
$$\schk_Y\cong\{E\in\cate{D}^b(\bp^2,\shb_0)\mid\deriver\Hom(\shb_1,E)=0\}$$
so that there exists an essentially surjective functor $\cate{D}^b(\bp^2,\shb_0)\rightarrow\schk_Y$.
\end{theorem}

It suffices to show $\Rdim\cate{D}^b(\bp^2,\shb_0)=2$ and for this purpose we need to choose a line $L$ such that the discriminant curve $D$ of the fibration $\tilde{Y}\rightarrow\bp^2$ is smooth. Such a line is guaranteed by \cite[Corollary 5.1.23(iv)]{HuCu}.

The following section uses the Clifford algebra description and results in \cite{Bea00,Ku08} to conclude Theorem \ref{1_main}.

\section{Proof of the main result}\label{00_S4}
Henceforth we will fix such a line $L\subset Y$. In this case, the discriminant curve $D\subset\bp^2$ of $\tilde{Y}\rightarrow\bp^2$ is a smooth plane quintic. 

Using \cite[Remark 4.4 and Proposition 4.2(a)]{Bea00}, the smooth curve $D$ can be written as $D=V(\det M(t))$ where $M(t)=\sum_{i=1}^3t_iM_i$ is a symmetric $5\times 5$ matrix of linear forms with parameters in $\bp^2$.

In this case, one can construct a quadric fibration $Q\rightarrow \bp^2$ with discriminant $D$ by a complete intersection of quadrics.

\begin{proposition}\label{4_cubic-3fold-prepre}
Consider the quadric $Q_i\subset\bp^4$ defined by $q_i(x)=x^TM_ix$ for $i=1,2,3$. Then $C:=Q_1\cap Q_2\cap Q_3$ is a smooth complete intersection.
	
\begin{proof}
Since $D$ is smooth, $M(t)\neq 0$ for every $t\in\bp^2$, as otherwise all first derivatives of $\det M$ would vanish there. Thus the quadrics $V(\sum_{i=1}^3 t_iq_i)$ form a flat quadric fibration $Q\to\bp^2$ whose discriminant is exactly the smooth curve $D$ (see \cite[Pages 1349 and 1367]{Ku08}).

It is easy to see that $C\neq\varnothing$. Each $[x]\in C$ defines a section $t\mapsto(x,t)$ of the fibration $Q\rightarrow\bp^2$. By \cite[Remark~1.3.3]{ABB14}, this section meets each fiber at a smooth point. Hence one has $
\sum_{i=1}^3 t_i\nabla q_i(x)\neq 0
$ for every non-trivial point $(t_1,t_2,t_3)\in\bc^3$. The three gradients are therefore linearly independent, so $C$ is a smooth complete intersection by the Jacobian criterion.
\end{proof}
\end{proposition}

Let $\shb'_0$ be the sheaf of even parts of the Clifford algebra for the complete intersection $C$ of quadrics or equivalently $Q\rightarrow\bp^2$ in Proposition \ref{4_cubic-3fold-prepre}.

\begin{corollary}\label{4_cubic-3fold-pre}
Under the setups above, one has $\Rdim\cate{D}^b(\bp^2,\shb'_0)\leq2$.

\begin{proof}
According to \cite[Theorem 5.5]{Ku08}, one has $\cate{D}^b(\bp^2,\shb'_0)=\langle E,\cate{D}^b(C)\rangle$ for some exceptional object $E$. Then 
$$\Rdim\cate{D}^b(\bp^2,\shb'_0)\leq 1+\Rdim\cate{D}^b(C)+\Rdim\langle E\rangle=2$$
using Example \ref{2_Rdim-exceptional}, \cite[Theorem 6]{Or09}, and Lemma \ref{2_Rdim-low-bound}.
\end{proof}
\end{corollary}

This, together with the Clifford algebra representation of $\schk_Y$, ensures the statement below. The proof is motivated by \cite[Lemma 3.8]{BF12}.

\begin{proposition}\label{4_cubic-3fold-ppst}
One has $\Rdim\cate{D}^b(\bp^2,\shb_0)=2$.

\begin{proof}
The conic fibration $\tilde{Y}\rightarrow\bp^2$ and the quadric fibration $Q\rightarrow\bp^2$ have the same smooth discriminant and therefore have only simple degenerations by \cite[Proposition 1.2.5]{ABB14}. The underlying vector bundles of these fibrations have odd ranks 3 and 5, respectively. So, by \cite[Section 1.7]{ABB14}, the discriminant stack of each fibration is the root stack $\schx=\sqrt[2]{(\bp^2,D)}$.

According to \cite[Section 3.6]{Ku08} and \cite[Proposition 1.7.2]{ABB14}, one has
$$\cate{D}^b(\bp^2,\shb_0)\cong\cate{D}^b(\schx,\alpha)\quad\textup{and}\quad\cate{D}^b(\bp^2,\shb'_0)\cong\cate{D}^b(\schx,\alpha')$$
for some Brauer classes $\alpha,\alpha'$ on $\schx$ representing some Azumaya algebra. 

Choose a positive-rank $(\alpha-\alpha')$-twisted vector bundle $\shv$ on $\schx$. Tensoring with $\shv$ gives a functor $\cate{D}^b(\schx,\alpha')\rightarrow\cate{D}^b(\schx,\alpha)$. Every $\alpha$-twisted object $E$ is a summand of $(E\otimes\shv^\vee)\otimes\shv$ since the trace map $\shv^\vee\otimes\shv\rightarrow\sho_{\schx}$ splits (we are working on the field of complex numbers). Thus tensoring with $\shv$ has dense essential image. The same argument applies to tensoring with $\shv^\vee$ in the opposite direction. Consequently, one has $$\Rdim\cate{D}^b(\bp^2,\shb_0)=\Rdim\cate{D}^b(\bp^2,\shb'_0)\leq2$$
by Lemma \ref{2_Rdim-dense} and Corollary \ref{4_cubic-3fold-pre}.

Conversely, $\sho_{\bp^2}$ is a direct summand of $\shb_0$ as an $\sho_{\bp^2}$-module (see \cite[(2.1)]{BMMS12}). Thus any given object $E$ in $\cate{D}^b(\bp^2)$ is a summand of the underlying complex of the tensor product $E\otimes_{\sho_{\bp^2}}\shb_0$. Then Lemma \ref{2_Rdim-dense} ensures that
$$\Rdim\cate{D}^b(\bp^2,\shb_0)\geq \Rdim\cate{D}^b(\bp^2)=2$$
where the right hand side is \cite[Example 7.7]{Rou08}. So $\Rdim\cate{D}^b(\bp^2,\shb_0)=2$.
\end{proof}
\end{proposition}

Now we are able to conclude the main result of this note.

\begin{corollary}\label{4_cubic-3fold}
Consider a cubic threefold $Y$, then $1\leq\Rdim\schk_Y\leq 2$.

\begin{proof}
Theorem \ref{3_cubic-3fold-BMMS} provides an essentially surjective functor $\cate{D}^b(\bp^2,\shb_0)\rightarrow\schk_Y$, so one can get the upper bound by Lemma \ref{2_Rdim-dense} and Proposition \ref*{4_cubic-3fold-ppst}. 
	
The lower bound follows by applying Lemma \ref{2_Rdim-low-bound} to the semiorthogonal decomposition in Theorem \ref{3_cubic-3fold-BMMS} using Example \ref{2_Rdim-exceptional} and Proposition \ref{4_cubic-3fold-ppst}. 
\end{proof}
\end{corollary}

\section*{Acknowledgments}
This is an updated version of the remaining part of the author's master thesis at the University of Bonn (the first part is \cite{Liu24}) in 2023. The author thanks his master supervisor Daniel Huybrechts for guidance and thanks Shizhuo Zhang for conversations at that point.

The upload of this note was postponed in the hope of determining the exact value of $\Rdim\schk_Y$. However, the current complicated situation has caused the author to change his mind. The author would like to thank his doctoral advisors Laura Pertusi and Paolo Stellari for support.

\section*{AI Disclosure}
The arguments presented in this note are worked out by the author while the author acknowledges the use of AI for editorial corrections.


\begin{thebibliography}{plain}
	\bibitem{ABB14} Asher Auel, Marcello Bernardara, Michele Bolognesi. Fibrations in complete intersections of quadrics, Clifford algebras, derived categories, and rationality problems. \emph{Journal de Mathématiques Pures et Appliquées}, 102(1): 249-291, 2014.
	\bibitem{BC23} Shaoyun Bai, Laurent Côté. On the Rouquier dimension of wrapped Fukaya categories and a conjecture of Orlov. \emph{Compositio Mathematica}, 159(3): 437-487, 2023.
	\bibitem{BF12} Matthew Ballard, David Favero. Hochschild dimensions of tilting objects. \emph{International Mathematics Research Notices}, 2012(11): 2607-2645, 2012.
	\bibitem{BFK14} Matthew Ballard, David Favero, Ludmil Katzarkov. A category of kernels for equivariant factorizations, II: Further implications. \emph{Journal de Mathématiques Pures et Appliquées}, 102(4): 702-757, 2014.
	\bibitem{Bea00} Arnaud Beauville. Determinantal hypersurfaces. \emph{Michigan Mathematical Journal}, 48(1): 39-64, 2000.
	\bibitem{BBD82} Alexander Beilinson, Joseph Bernstein, Pierre Deligne. Faisceaux pervers. \emph{Astérisque}, no.~100: 5-171, 1982.
	\bibitem{BMMS12} Marcello Bernardara, Emanuele Macrì, Sukhendu Mehrotra, Paolo Stellari. A categorical invariant for cubic threefolds. \emph{Advances in Mathematics}, 229(2): 770-803, 2012. 
	\bibitem{BVB03} Alexei Bondal, Michel Van den Bergh. Generators and representability of functors in commutative and noncommutative geometry. \emph{Moscow Mathematical Journal}, 3(1): 1-36, 2003.
	\bibitem{Car26} Nuno Filipe Cardoso. Vector bundle generators and Orlov’s conjecture. Preprint, \href{https://hexagonmath.org/pdf/2612.02794v1}{hexagon:2612.02794v1}, 2026.
	\bibitem{DJR25} Hannah Dell, Augustinas Jacovskis, Franco Rota. Cyclic covers: Hodge theory and categorical Torelli theorems. \emph{International Mathematics Research Notices}, 2025(10): rnaf120, 2025.
	\bibitem{Ela15} Alexey Elagin. On equivariant triangulated categories. Preprint, \href{https://arxiv.org/pdf/1403.7027v2}{arXiv:1403.7027v2}, 2015.
	\bibitem{Ela22} Alexey Elagin. Calculating dimension of triangulated categories: Path algebras, their tensor powers and orbifold projective lines. \emph{Journal of Algebra}, 592: 357-401, 2022.
	\bibitem{EL21} Alexey Elagin, Valery Lunts. Three notions of dimension for triangulated categories. \emph{Journal of Algebra}, 569: 334-376, 2021.
	\bibitem{FH23} David Favero, Jesse Huang. Rouquier dimension is Krull dimension for normal toric varieties. \emph{European Journal of Mathematics}, 9(4): article number 91, 2023.
	\bibitem{FLZ24} Soheyla Feyzbakhsh, Zhiyu Liu, Shizhuo Zhang. New perspectives on categorical Torelli theorems for del Pezzo threefolds. \emph{Journal de Mathématiques Pures et Appliquées}, 191: 103627, 2024.
	\bibitem{HHL24} Andrew Hanlon, Jeff Hicks, Oleg Lazarev. Resolutions of toric subvarieties by line bundles and applications. \emph{Forum of Mathematics, Pi}, 12: e24, 1-58, 2024.
	\bibitem{HS26} Xianyu Hu, Maximilian Schimpf. Rouquier dimension of regular schemes. Preprint, \href{https://hexagonmath.org/pdf/2612.01889v1}{hexagon:2612.01889v1}, 2026.
	\bibitem{HuCu} Daniel Huybrechts. \emph{The Geometry of Cubic Hypersurfaces}. Cambridge University Press, 2023.
	\bibitem{HR19} Daniel Huybrechts, Jørgen Vold Rennemo. Hochschild cohomology versus the Jacobian ring and the Torelli theorem for cubic fourfolds. \emph{Algebraic Geometry}, 6(1): 76-99, 2019.
	\bibitem{Isk77} Vasilii A. Iskovskih. Fano 3-folds. I. \emph{Mathematics of the USSR-Izvestiya}, 11(3): 485-527, 1977.
	\bibitem{Ka88} Mikhail Kapranov. On the derived categories of coherent sheaves on some homogeneous spaces. \emph{Inventiones mathematicae}, 92(3): 479-508, 1988. 
	\bibitem{KP26} Yaroslav Khromenkov, Dmitrii Pirozhkov. Rouquier dimension of gluings of curve-like categories. Preprint, \href{https://arxiv.org/abs/2612.20281v1}{arXiv:2612.20281v1}, 2026.
	\bibitem{Ku04} Alexander Kuznetsov. Derived categories of cubic and $V_{14}$ threefolds. \emph{Proceedings of the Steklov Institute of Mathematics}, 246(3): 171-194, 2004.
	\bibitem{Ku08} Alexander Kuznetsov. Derived categories of quadric fibrations and intersections of quadrics. \emph{Advances in Mathematics}, 218(5): 1340-1369, 2008.
	\bibitem{Ku09} Alexander Kuznetsov. Derived categories of Fano threefolds. \emph{Proceedings of the Steklov Institute of Mathematics}, 264(1): 110-122, 2009.
	\bibitem{Ku10} Alexander Kuznetsov. Derived categories of cubic fourfolds. In \emph{Cohomological and Geometric Approaches to Rationality Problems: New Perspectives}, Progress in Mathematics 282, 219-243, 2010.
	\bibitem{Ku19} Alexander Kuznetsov. Calabi--Yau and fractional Calabi--Yau categories. \emph{Journal für die reine und angewandte Mathematik}, 2019(753): 239-267, 2019.
	\bibitem{KP17} Alexander Kuznetsov, Alexander Perry. Derived categories of cyclic covers and their branch divisors. \emph{Selecta Mathematica: New Series}, 23: 389-423, 2017.
	\bibitem{LRZ26} Xun Lin, Jørgen Vold Rennemo, Shizhuo Zhang. Categorical Torelli theorems for weighted hypersurfaces. \emph{Advances in Mathematics}, 503 (Part C): 111271, 2026.
	\bibitem{LZ25} Xun Lin, Shizhuo Zhang. Serre algebra, matrix factorization and categorical Torelli theorem for hypersurfaces. \emph{Mathematische Annalen}, 391(1): 163-177, 2025.
	\bibitem{Liu24} Ziqi Liu. On Fourier--Mukai type autoequivalences of Kuznetsov components of cubic threefolds. \emph{Mathematische Nachrichten}, 297(5): 1866-1878, 2024.
	\bibitem{Ol23} Noah Olander. Ample line bundles and generation time. \emph{Journal für die reine und angewandte Mathematik}, 2023(800): 299-304, 2023.
	\bibitem{Or09} Dmitri Orlov. Remarks on generators and dimensions of triangulated categories. \emph{Moscow Mathematical Journal}, 9(1): 143-149, 2009.
	\bibitem{Pir23} Dmitrii Pirozhkov. Rouquier dimension of some blow-ups. \emph{European Journal of Mathematics}, 9(2): article number 45, 2023.
	\bibitem{Pir24} Dmitrii Pirozhkov. A categorical Torelli theorem for hypersurfaces. \emph{Bulletin of the London Mathematical Society}, 56(10): 3075-3089, 2024.
	\bibitem{Rou06} Raphaël Rouquier. Representation dimension of exterior algebras. \emph{Inventiones mathematicae}, 165(2): 357-367, 2006. 
	\bibitem{Rou08} Raphaël Rouquier. Dimensions of triangulated categories. \emph{Journal of $K$-Theory}, 1(2): 193-256, 2008.
	\bibitem{Sun19} Chao Sun. A note on equivariantization of additive categories and triangulated categories. \emph{Journal of Algebra}, 534: 483-530, 2019.
\end{thebibliography}
\end{document}